\documentclass[11pt,a4paper]{article}
\usepackage[margin=26mm]{geometry}
\usepackage[T1]{fontenc}
\usepackage{graphicx,lmodern,amsmath,amssymb,amsthm,placeins,tikz,booktabs,microtype}
\usepackage[numbers]{natbib}
\usepackage[hidelinks]{hyperref}
\usetikzlibrary{arrows.meta}
\newtheorem{theorem}{Theorem}
\newtheorem{proposition}[theorem]{Proposition}
\newtheorem{lemma}[theorem]{Lemma}

\newcommand{\Q}{\mathbb{Q}}
\newcommand{\Z}{\mathbb{Z}}
\newcommand{\F}{\mathbb{F}_{11}}
\newcommand{\V}{\mathcal P}

\title{The smallest switching components\\for seven lattice directions}
\author{\href{https://orcid.org/0000-0002-6055-9987}{Daichi Sato}\\[4pt]
\small Department of Electrical and Control Systems Engineering\\
\small National Institute of Technology (KOSEN), Toyama College, Japan\\
\small\texttt{daichi.sato@nc-toyama.ac.jp}}
\date{}
\begin{document}
\maketitle
\begin{abstract}
We determine the minimum size of a switching component for seven lattice directions in the plane. Any seven pairwise nonparallel lattice directions uniquely determine every subset of $\Z^2$ of cardinality at most nine. Together with a known ten-point construction, this gives $n(2,7)=10$.

The key step is to recover one additional degree of moment information. Seven X-rays give equality of moments through degree six, which places any putative counterexample on a common cubic. On this cubic we prove equality through degree seven, without a cardinality bound. The arithmetic ingredient is a full-rank property of the catalecticant of a binary septic with seven distinct rational projective roots, established by reduction modulo $11$. Polynomial interpolation and the rational symmetries of conics then yield uniqueness. The exact threshold is formally verified in Lean.
\end{abstract}
\noindent\small\textbf{MSC 2020.} 52C05 (primary), 94A08 (secondary).\\
\textbf{Keywords.} Discrete tomography, switching components, catalecticants, Lean.
\normalsize
\section{Introduction}
Discrete tomography studies the determination of finite lattice sets from their discrete X-rays~\cite{AG,GG}. On a prescribed lattice rectangle, four suitably chosen directions distinguish all subsets of the rectangle~\cite{BDP}. More generally, conditions on the measuring directions can guarantee uniqueness on a prescribed finite grid~\cite{ADP}. For sets whose locations are unrestricted, one can still obtain uniqueness guarantees by bounding the number of points. Alpers and Larman~\cite{AL} quantified such guarantees by bounding the size of the smallest sets that can have identical X-rays.

For $A\subset\Z^2$ finite and $d=(u,v)\in\Z^2$ nonzero, the discrete X-ray of $A$ along lines perpendicular to $d$ is the line count
\[
 X_d A(t)=\#\{(x,y)\in A:ux+vy=t\}\qquad(t\in\Z).
\]
Nonzero scalar multiples of $d$ represent the same direction. If two distinct sets have identical X-rays in the measured directions, deleting their common points preserves the equality of the line counts. The resulting pair of disjoint nonempty sets is a switching component~\cite{Ghiglione,HT}.

Let $n(2,m)$ be the smallest number of points per set in a switching component in $\Z^2$ for some $m$ pairwise nonparallel lattice directions. This is the quantity $\psi_{\Z^2}(m)$ of Alpers and Larman~\cite{AL} and the planar case of Alpers and Gritzmann's Problem~1~\cite{AG}. Below $n(2,m)$, every choice of $m$ pairwise nonparallel lattice directions uniquely determines the set~\cite[Section 3.4]{Ghiglione}. At $n(2,m)$, a switching component exhibits a choice of directions for which the same data arise from two distinct sets.

The minimum depends on whether the points are restricted to a lattice. For point sets in $\mathbb{R}^2$, the corresponding minimum is $m$. R\'enyi's theorem gives the lower bound, and the two sets obtained by assigning alternate vertices of a regular $2m$-gon to different sets attain it~\cite[Theorem 3 and p.~139]{Renyi}. On the integer lattice, the lower bound is $n(2,m)\ge m+1$ for $m\ge7$~\cite[Theorem 2.2]{AL}.

For $2\le m\le6$, equality $n(2,m)=m$ holds precisely for $m=2,3,4,6$~\cite[Theorem~2.2]{AL}. In particular, $n(2,5)>5$, and dropping one direction from a six-direction example gives $n(2,5)\le6$.

For large $m$, Alpers~\cite[Introduction and Theorem~1.1]{Alpers26} discusses the bound $m+\tfrac12\sqrt m-O(1)$ obtained from earlier geometric results and proves
\[
  n(2,m)\ge m^2/9-O(m\log m)
\]
using a $2$-adic estimate for catalecticant ranks. This asymptotic estimate leaves the exact value at seven directions open. Here we use a catalecticant at a fixed degree. Reduction modulo $11$ gives full column rank, which lets us exploit a cubic equation for the points.

\begin{figure}[!htbp]
\centering
\includegraphics[width=104mm]{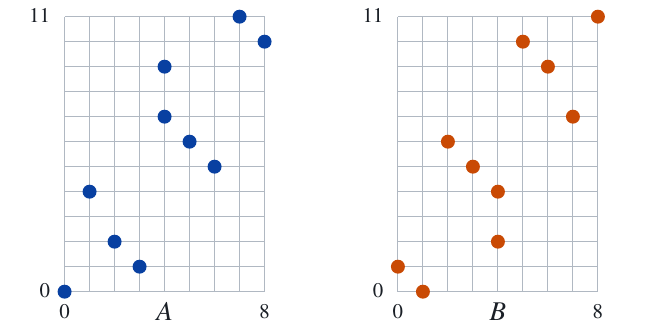}
\caption{Ten-point switching component on a $9\times12$ lattice grid. The blue set $A$ (left) and orange set $B$ (right) are distinct and have identical discrete X-rays for the seven normals listed in Section~\ref{sec:sharpness}. The two sets are plotted separately using the point coordinates of the example in Fig.~12(b) of the arXiv version of Alpers and Gritzmann~\cite{AG}.}
\label{fig:example}
\end{figure}

For $m=7$, the bound $n(2,m)\ge m+1$ guarantees uniqueness for sets of at most seven points for every choice of seven pairwise nonparallel lattice directions. The example in Figure~\ref{fig:example} gives $n(2,7)\le10$~\cite[Fig.~12(b) of the arXiv version]{AG}. These two bounds thus leave three possible values for $n(2,7)$. We eliminate eight and nine by proving uniqueness for every set of at most nine points.

\begin{theorem}\label{thm:main}
Let $d_1,\ldots,d_7\in\Z^2$ be nonzero, pairwise nonparallel normals, and let $A,B\subset\Z^2$ be finite sets of size at most nine. If $X_{d_i}A(t)=X_{d_i}B(t)$ for every $i=1,\ldots,7$ and $t\in\Z$, then $A=B$. Consequently, $n(2,7)=10$.
\end{theorem}

\begin{center}
\begin{tabular}{@{}lrrrrrr@{}}
\toprule
Directions $m$ & 2 & 3 & 4 & 5 & 6 & \textbf{7}\\
Minimum $n(2,m)$ & 2 & 3 & 4 & 6 & 6 & \textbf{10}\\
\bottomrule
\end{tabular}
\end{center}

Two features of cubic polynomials explain the threshold. First, the space of plane polynomials of degree at most three has dimension ten, so any nine points lie on a cubic. Equality of moments through degree six then puts the other set on the same cubic, by applying the moment identity to the square of its equation. Second, two cubic interpolants and a linear factor have combined degree at most seven. This is precisely the degree needed in our argument to separate a point on an irreducible cubic.

The difficulty is that seven X-rays determine moments only through degree six by direct interpolation. In Section~\ref{sec:moments} we recover the missing degree from the cubic equation and a rank calculation. Section~\ref{sec:irr} uses this extra degree to exclude an irreducible cubic. For a reducible cubic, we show in Section~\ref{sec:red} that the seven directions force more rational symmetries of the difference set than it can admit. Section~\ref{sec:sharpness} gives the matching upper bound and describes the formal verification.

\FloatBarrier

\section{From X-rays to seventh-order moments}\label{sec:moments}
Suppose that $A$ and $B$ are distinct sets satisfying the hypotheses of Theorem~\ref{thm:main}. Delete their common points and keep the labels $A$ and $B$ for the remaining sets. This preserves equality of the X-rays. Summing the line counts in any measured direction gives the cardinality, so the two remaining sets have the same size. They are disjoint and nonempty, with at most nine points each. Set $S=A\cup B$, so $|S|\le18$. These assumptions remain in force until the uniqueness proof is complete.

\begin{figure}[!htbp]
\centering
\begin{tikzpicture}[
  every node/.style={font=\small,align=center},
  diagram box/.style={draw,inner sep=5pt,minimum height=9mm},
  branch/.style={diagram box,text width=5.8cm,minimum height=20mm},
  flow/.style={-{Stealth[length=2.6mm]},thick}
]
\node[diagram box] (start) at (0,0)
  {Equal X-rays in seven directions, with at most nine points per set};
\node[diagram box] (cubic) at (0,-1.38)
  {Common cubic $P$ and equal moments through degree seven};
\node[branch] (irreducible) at (-3.35,-3.82)
  {\textbf{Irreducible $P$ over $\Q$}\\[2pt]
   Interpolation isolates one point};
\node[branch] (reducible) at (3.35,-3.82)
  {\textbf{Reducible $P=L_0Q$ over $\Q$}\\[2pt]
   All points lie on $Q=0$\\
   Seven symmetries required};
\draw[flow] (start.south) -- (cubic.north);
\coordinate (split) at ([yshift=-5mm]cubic.south);
\draw[thick] (cubic.south) -- (split);
\draw[flow] (split) -| (irreducible.north);
\draw[flow] (split) -| (reducible.north);
\end{tikzpicture}
\caption{Proof strategy for Theorem~\ref{thm:main}. If $P$ is irreducible, a polynomial isolates one point, contradicting moment equality. If $P$ is reducible, the seven directions force seven distinct rational linear symmetries of determinant one on the difference set $S-S$. That set admits at most six such symmetries.}
\label{fig:argument}
\end{figure}
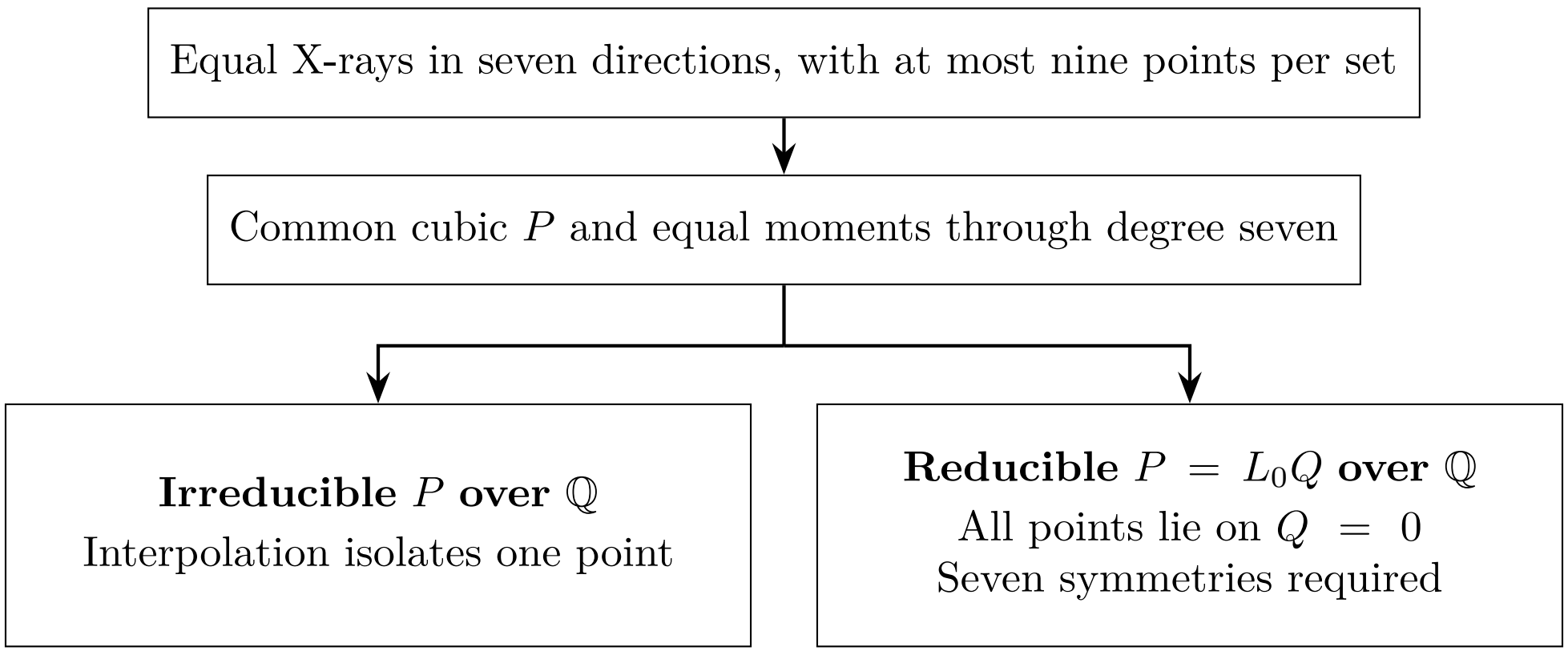

Write $\V_k=\Q[x,y]_{\le k}$ and define the difference of polynomial sums by
\[
 \Lambda(f)=\sum_{p\in A}f(p)-\sum_{p\in B}f(p).
\]
The following argument uses the X-ray equalities to show that $\Lambda$ vanishes on $\V_7$. Figure~\ref{fig:argument} shows how this identity enters the two cases of the proof.

Fix a nonnegative integer $k$. In each direction we weight the count on the line $u_ix+v_iy=t$ by $t^k$ and sum over the lines. The degree-$k$ binary form $F_k(U,V)=\Lambda((Ux+Vy)^k)$ satisfies
\[
 F_k(u_i,v_i)=\sum_t t^k\bigl(X_{d_i}A(t)-X_{d_i}B(t)\bigr)=0.
\]
The binomial expansion gives
\[
 F_k(U,V)=\sum_{j=0}^{k}\binom{k}{j}U^{k-j}V^j
               \Lambda(x^{k-j}y^j).
\]
For example, the coefficient of $UV$ in $F_2$ is $2\Lambda(xy)$. A nonzero binary form of degree $k$ has at most $k$ projective zeros. The seven normals give seven distinct projective zeros of $F_k$, so $F_k=0$ for $0\le k\le6$. Its coefficients therefore show that all mixed-moment differences through degree six vanish: $\Lambda(\V_6)=0$.

Since $\dim\V_3=10>|A|$, the evaluation map from $\V_3$ to $\Q^A$ has a nontrivial kernel. Choose a nonzero polynomial $P$ in this kernel. Its square has degree at most six, so
\[
 \sum_{p\in B}P(p)^2=\sum_{p\in A}P(p)^2=0.
\]
Each summand is nonnegative, so $P$ also vanishes on $B$. If $\deg P<3$, replace $P$ by $x^{3-\deg P}P$. The resulting nonzero polynomial still vanishes on $S$ and has degree exactly three.

In degree seven, the seven projective zeros determine $F_7$ up to a scalar. The cubic $P$ supplies additional equations for that scalar, and the following rank lemma ensures that they force it to vanish.

\begin{lemma}\label{lem:rank}
For any seven distinct points $[u_i:v_i]\in\mathbb P^1(\Q)$, let $G(U,V)=\prod_{i=1}^7(v_iU-u_iV)$ and write $G=\sum_{j=0}^7\binom7j h_j U^{7-j}V^j$. The $5\times4$ catalecticant matrix $H=(h_{r+j})_{0\le r\le4,\,0\le j\le3}$ has column rank four over $\Q$.
\end{lemma}
Appendix~\ref{app:rank} proves the lemma. To compare with Alpers~\cite[Lemma~4.2]{Alpers26}, take $m=q=7$ and $r=3$ in his notation. The parameter $k=\max\{0,\lceil7/3\rceil-2\lfloor\log_2 7\rfloor\}$ is zero, so that estimate gives only rank at least one. Here all four columns must be independent.
\begin{proposition}[Extension of moment identities]\label{prop:extension}
Let $A,B\subset\Q^2$ be finite sets whose line counts agree for seven pairwise nonparallel rational normals at every rational line label. If $A\cup B$ lies on a cubic over $\Q$, then
\[
\sum_{p\in A}f(p)=\sum_{p\in B}f(p)\qquad(f\in\V_7).
\]
\end{proposition}
\begin{proof}
For rational points and normals use the same line-count formula with $t\in\Q$. Multiplying a normal by a nonzero integer merely relabels the lines, so we may clear denominators. Write $P$ for a defining polynomial of degree three. Use $\Lambda$ and $F_k$ as above for these sets. The projective zero argument, now summing over rational labels, gives $\Lambda(\V_6)=0$ without any cardinality restriction. Each projective zero $[u_i:v_i]$ gives the factor $v_iU-u_iV$ of $F_7$. Their product has degree seven, so $F_7=cG$ for some $c\in\Q$. Comparing coefficients gives $\Lambda(x^{7-j}y^j)=c h_j$ for $0\le j\le7$. Write the degree-three part of $P$ as $\sum_{j=0}^3 a_jx^{3-j}y^j$, where $a\ne0$.

Taking $\Lambda$ of $P x^{4-r}y^r$ for $0\le r\le4$ gives
\[
 0=\sum_{j=0}^3a_j\Lambda(x^{7-r-j}y^{r+j})
   =c\sum_{j=0}^3 a_jh_{r+j}.
\]
The terms from the lower-degree part of $P$ vanish because $\Lambda(\V_6)=0$. The five equalities give $cHa=0$ for $a=(a_0,a_1,a_2,a_3)^\mathsf{T}$. Since $a\ne0$ and Lemma~\ref{lem:rank} gives $Ha\ne0$, we have $c=0$. Thus $F_7=0$, proving the assertion.
\end{proof}
The argument also works for rational weights on a finite set $S$ on the cubic: if the weights sum to zero on every measured line, their weighted sum against any $f\in\V_7$ vanishes. Indeed, replace $\Lambda(f)$ throughout by $\sum_{p\in S}w(p)f(p)$. For the two-set statement the weights are $\mathbf1_A-\mathbf1_B$.

Returning to the disjoint sets of at most nine points, the common cubic constructed above and Proposition~\ref{prop:extension} give
\begin{equation}\label{eq:mom}
                         \Lambda(\V_7)=0.
\end{equation}
In particular, if a polynomial $f\in\V_7$ vanishes at every point of $S$ except a specified point $p$, then $f(p)=0$ as well, since $\Lambda(f)$ is either $f(p)$ or $-f(p)$.

\section{An irreducible common cubic}\label{sec:irr}
We need only the following special case of B\'ezout's bound. We give a short linear-algebraic proof to keep the argument self-contained.
\begin{lemma}\label{lem:intersect}
Let $P\in\Q[x,y]$ be irreducible of degree three, and suppose $R\in\V_3$ is not divisible by $P$. If both vanish on a set $S\subset\Q^2$ of at most 18 points, then $|S|\le9$.
\end{lemma}
\begin{proof}
Since $|S|\le18$, polynomials of degree at most $17$ suffice to interpolate arbitrary values on $S$. Indeed, for each $p\in S$, choose, for each $q\in S\setminus\{p\}$, an affine linear factor vanishing at $q$ but nonzero at $p$. Normalize their product to take the value one at $p$. Thus the kernel of evaluation on $S$ has dimension $\dim\V_{17}-|S|=171-|S|$.

To bound this kernel from below, multiply $P$ and $R$ by polynomials of degree at most $17-3=14$. This gives the map $T\colon\V_{14}^2\to\V_{17}$, $(E,F)\mapsto EP+FR$.

If $EP+FR=0$, then $P$ divides $FR$. Since $P$ is prime and $P\nmid R$, write $F=WP$. It follows that $E=-WR$ and $\deg W\le11$ when $W\ne0$. Conversely, every $W\in\V_{11}$ gives a pair $(-WR,WP)$ in the kernel. This parametrization is injective because $P\ne0$. Using $\dim\V_d=\binom{d+2}{2}$, we obtain
\[\dim\operatorname{im}T=240-78=162.\]
Every element of $\operatorname{im}T$ vanishes on $S$. Hence $162\le171-|S|$, giving $|S|\le9$.
\end{proof}

Each of the seven measured lines through a point $p\in A$ must also contain a point of $B$, because the X-rays agree. These opposite-color partners are distinct, since the lines meet only at $p$ and $p\notin B$. Exchanging $A$ and $B$ gives $|A|,|B|\ge7$, hence $14\le |S|\le18$.

Assume now that $P$ is irreducible. Every $R\in\V_3$ that vanishes on $A$ also vanishes on $B$, by applying~\eqref{eq:mom} to $R^2$. Because $|S|>9$, Lemma~\ref{lem:intersect} forces $P$ to divide $R$. As $\deg R\le3$, this gives $R\in\Q P$.

Thus evaluation on $A$ has a one-dimensional kernel and rank nine. Since $|A|\le9$, we have $|A|=9$ and evaluation on $A$ is onto. The same argument applies to $B$.

These surjective evaluation maps allow us to prescribe values on either set. Fix $p\in A$ and take $R\in\V_3$ with $R(p)=1$ and $R(A\setminus\{p\})=0$.

For any $q\in B$, choose $T_q\in\V_3$ equal to one at $q$ and zero at the other points of $B$. Choose an affine linear $\ell$ that vanishes at $p$ and is nonzero at $q$. The product $RT_q\ell$ has degree at most $3+3+1=7$, so~\eqref{eq:mom} equates its sums on $A$ and $B$:
\[
\begin{aligned}
 \sum_{z\in A}R(z)T_q(z)\ell(z)&=R(p)T_q(p)\ell(p)=0,\\
 \sum_{z\in B}R(z)T_q(z)\ell(z)&=R(q)T_q(q)\ell(q)=R(q)\ell(q).
\end{aligned}
\]
Thus $R(q)=0$ for every $q\in B$. Together with the prescribed values on $A$, this yields $\Lambda(R)=1$, contrary to~\eqref{eq:mom}.

\section{A reducible common cubic}\label{sec:red}
We first remove a linear component by counting points. We then use the remaining quadratic equation to turn the seven directions into symmetries of a finite set. For a polynomial $Q$, write $Z(Q)=\{p\in\Q^2:Q(p)=0\}$.
\begin{lemma}\label{lem:line}
Assume the standing hypotheses of Section~\ref{sec:moments}, including \eqref{eq:mom}. If $S\subset L\cup Z(Q)$, where $L$ is an affine line and $Q$ is a nonzero polynomial of degree at most two, then $S\subset Z(Q)$.
\end{lemma}
\begin{proof}
Suppose some point of $S$ lies outside $Z(Q)$. Then the sum of $Q^2$ over the set containing that point is positive. The two sums are equal by~\eqref{eq:mom}, so both $A$ and $B$ contain a point outside $Z(Q)$. Both chosen points lie on $L$ because $S\subset L\cup Z(Q)$.

Through each chosen point, at least six measured lines are transverse to $L$. As in the irreducible case, each such line has a distinct opposite-color partner. Each partner is off $L$ because the measured line meets $L$ only at the chosen point. This gives at least six partners of each color, hence at least 12 points off $L$.

There are at least seven points off $Z(Q)$. Otherwise choose $p\in S$ off $Z(Q)$, and for each of the at most five other points off $Z(Q)$ choose a line factor vanishing there and nonzero at $p$. Their product times $Q$ separates $p$ from $S\setminus\{p\}$ in degree at most seven, contrary to~\eqref{eq:mom}.

By the cover assumption, the points off $L$ and those off $Z(Q)$ form disjoint subsets of $S$. Their lower bounds add to $|S|\ge12+7=19>18$.
\end{proof}

A reducible cubic over $\Q$ has a linear factor, since the degrees of its nonconstant factors add to three. Write $P=L_0Q$ with $\deg L_0=1$ and $\deg Q=2$. Taking $L=Z(L_0)$ in Lemma~\ref{lem:line} places $S$ on $Z(Q)$.

The same lemma rules out a configuration contained in the union of two affine lines defined over $\Q$. Indeed, taking the equation of one line as $Q$ places all of $S$ on that line. A measured line transverse to it through any point of $S$ would then contain no opposite-color partner, contrary to equality of the X-rays. This also excludes the case where $Q$ is a scalar multiple of the square of a rational linear polynomial.

\begin{lemma}\label{lem:conic}
Under the standing hypotheses of Section~\ref{sec:moments}, including \eqref{eq:mom}, $S$ cannot lie on the zero set of a nonzero quadratic $Q\in\Q[x,y]$.
\end{lemma}
\begin{proof}
Write $Q(z)=q(z)+b(z)+c$, with $q$ homogeneous quadratic and $b$ linear. For a direction vector $w$ of any measured line, $q(w)\ne0$. Indeed, take $p$ and an opposite-color partner in direction $w$. If $q(w)=0$, the restriction $Q(p+tw)$ is affine in $t$ and has two distinct roots, so it vanishes identically on that line. The line equation is a rational linear factor of $Q$, placing $Z(Q)$ in a union of at most two affine lines defined over $\Q$, which was excluded above.

Let $\beta$ be the symmetric bilinear form with $q(z)=\beta(z,z)$. The affine map
\[
 R_w(z)=z-\frac{2\beta(z,w)+b(w)}{q(w)}w
\]
sends each $z\in S$ to the point corresponding to the other root of $Q(z+tw)=0$. In fact, one root is $t=0$, and equality of the X-rays supplies a point of the opposite color on the same line at some $t\ne0$. Since $q(w)\ne0$, the restriction is quadratic, so these are its only two roots. Thus $R_w$ exchanges the two points and $R_w(S)=S$.

Its rational linear part $M_w$ is the identity on $\{z:\beta(z,w)=0\}$ and sends $w$ to $-w$. It has determinant $-1$ and its $-1$ eigenspace is precisely $\Q w$. Thus the seven $M_w$ are distinct. Also $M_w(p-q)=R_w(p)-R_w(q)$, so each $M_w$ preserves $D=S-S$. The set $D$ spans $\Q^2$ because $S$ is not collinear.

The determinant-one subgroup $G$ of the rational linear stabilizer of $D$ is finite: a linear map is determined by its action on the spanning set $D$, so this group embeds in the permutations of $D$. It contains the seven distinct products $M_wM_{w_0}$ for a fixed measured direction $w_0$.

Averaging an inner product over $G$ gives a $G$-invariant inner product on $\mathbb R^2$. In an orthonormal basis for this inner product, $G$ is a finite subgroup of $\mathrm{SO}(2)$ and hence cyclic. A generator of order $r$ has trace $2\cos(2\pi k/r)$ with $\gcd(k,r)=1$. The trace is rational and is an algebraic integer, being a sum of roots of unity. The trace belongs to $\{-2,-1,0,1,2\}$ and determines the order of the rotation: the respective orders are $2,3,4,6,1$. Hence $|G|\in\{1,2,3,4,6\}$ because $G$ is cyclic. This contradicts the existence of seven distinct elements of $G$.
\end{proof}

The irreducible and reducible cases exhaust the possibilities for the common cubic. This proves the uniqueness assertion of Theorem~\ref{thm:main} and the lower bound $n(2,7)\ge10$.

\paragraph{The role of rational coordinates.}
In the regular $14$-gon construction over $\mathbb{R}$, a rotation through $2\pi/7$ preserves each set of alternate vertices. In the conic case of the lattice proof, seven matching X-rays would force at least seven determinant-one rational symmetries of $S-S$. Rationality restricts the trace of a finite-order matrix to an integer. For the cyclic group obtained above, the resulting trace values allow at most six elements. This restriction rules out the conic configuration.

\section{Sharpness and formal verification}\label{sec:sharpness}
The ten-point construction in Figure~\ref{fig:example} is due to Alpers and Gritzmann~\cite[Fig.~12(b) of the arXiv version]{AG}. For the two sets $A$ and $B$, the X-rays $X_{d_i}A$ and $X_{d_i}B$ agree for each of the seven normals
\[
 (d_1,\ldots,d_7)=\bigl((-1,0),\ (0,1),\ (-1,1),\ (-2,1),\
 (-3,1),\ (-1,2),\ (-3,2)\bigr).
\]
This gives $n(2,7)\le10$. Together with the lower bound proved above, it yields $n(2,7)=10$. The X-ray equalities for the displayed coordinates are also verified in Lean by \verb|ten_point_collision|.

\subsection*{Lean formalization}
The proof of Theorem~\ref{thm:main}, including the ten-point construction, has been verified in Lean~4. The \href{https://doi.org/10.5281/zenodo.25331622}{Zenodo archive (version~1.2, DOI~10.5281/zenodo.25331622)} contains the sources, build instructions, verification log and a guide relating the formal proofs to the arguments in this paper. The corresponding \href{https://github.com/dsato108/seven-directions/tree/7ec12cfb3ad1d6f0077ec0b11760983cde35baf1}{GitHub revision} is also available.

\begin{center}
\footnotesize
\renewcommand{\arraystretch}{1.20}
\setlength{\tabcolsep}{4pt}
\begin{tabular}{@{}p{0.47\linewidth}p{0.51\linewidth}@{}}
\hline
Mathematical statement & Lean declaration\\
\hline
Uniqueness on $\Q^2$ for seven nonparallel normals in $\Z^2$ & \verb|at_most_nine_unique_of_counts|\\
Uniqueness on $\Z^2$ for the same normals, with at most nine points in each set and equal counts for all $t\in\Z$ & \verb|integer_unique|\\
Ten-point example in Figure~\ref{fig:example} & \verb|ten_point_collision|\\
Minimum for $A,B\subseteq\{0,\ldots,8\}\times\{0,\ldots,11\}$ with the seven displayed normals & \verb|minimum_competing_size|\\
Least $n$ for which two distinct $n$-point subsets of $\Z^2$ have equal X-rays for some seven nonparallel integer normals & \verb|minimum_competing_size_in_plane|\\
Polynomial identity in Proposition~\ref{prop:extension} & \verb|proposition_three|\\
Rank four over $\Q$ in Lemma~\ref{lem:rank} & \verb|rank_four_of_seven_rational_directions|\\
Count of the $1{,}320$ normalized cases & \verb|normalizedCases_count|\\
A nonzero minor in every normalized case & \verb|normalizedCases_check|\\
\hline
\end{tabular}
\end{center}
The formal proof of Proposition~\ref{prop:extension} derives the polynomial identity from a weighted identity for monomials. Two other arguments differ in detail. The proof of projective normalization uses descent on a bound for absolute determinants within residue classes of size at least four. The proof for conics counts matrices by their trace and the sign of an off-diagonal entry.

\section{Concluding remarks}
The cardinality bound in Theorem~\ref{thm:main} provides a common cubic. Once that cubic is given, Proposition~\ref{prop:extension} recovers the seventh moments for sets of arbitrary size. This separation of the geometric and arithmetic steps suggests a more general question.

For $m$ directions and a common curve of degree $e<m$, the same calculation gives a catalecticant with $m-e+1$ rows and $e+1$ columns. Full column rank would extend the moment identities from degree $m-1$ to degree $m$. For which pairs $(m,e)$ with $2e\le m$ does every degree-$m$ binary form with $m$ distinct rational projective roots have this rank? Even when the rank condition holds, excluding point configurations on the resulting curves remains a separate geometric problem.

\appendix
\section{Full rank of the degree-seven catalecticant}\label{app:rank}
We first show that the rank is invariant under projective changes of the roots. We then choose representatives whose reductions modulo $11$ can be checked by a finite computation.

For $J(U,V)=\sum_j\binom7j h_jU^{7-j}V^j$, the matrix $(h_{r+j})$ represents the cubic differential operators applied to $J$, up to nonzero row factors. In detail the operator $\sum_{j=0}^3 a_j\partial_U^{3-j}\partial_V^j$ gives
\[
  7\cdot6\cdot5\sum_{r=0}^4\binom4r
      \left(\sum_{j=0}^3h_{r+j}a_j\right)U^{4-r}V^r.
\]
An invertible linear change of variables induces invertible changes on the space of cubic differential operators by the chain rule and on the space of quartic outputs by substitution. Thus the rank is invariant. More explicitly, write each linear factor of $G$ as $\det(w,p_i)$, where $w=(U,V)^\mathsf{T}$ and $p_i=(u_i,v_i)^\mathsf{T}$. For $M\in\mathrm{GL}_2(\Q)$, replacing each $p_i$ by $Mp_i$ gives
\[
 G'(w)=\det(M)^7G(M^{-1}w).
\]
The nonzero scalar does not affect rank. Rescaling any root representative also leaves the rank unchanged.

The normalization below is closely related to the $2$-adic balancing argument of Alpers~\cite[Lemma~4.1]{Alpers26}. Working modulo $11$ allows us to check the resulting configurations exhaustively. Our aim is to ensure that no more than three roots reduce to any one projective point.

Take integer homogeneous representatives $[a_i:b_i]$ for the roots, each with at least one coordinate not divisible by 11.

Suppose at least four reduce to the same class. If that class is infinity, first swap the two coordinates. For a finite crowded class $r$, apply the projective change $z\mapsto(z-r)/11$ in the coordinate $z=a/b$. The new vectors before rescaling are $(a_i-rb_i,11b_i)$. Divide both coordinates by 11 precisely inside the crowded class. All resulting vectors are again nonzero modulo 11.

For a pair of representatives, the 11-adic valuation of its nonzero determinant drops by one when both points were in the crowded class, is unchanged for a cross pair, and increases by one when both were outside. Hence the sum of the valuations over all unordered pairs decreases by $\binom{k}{2}-\binom{7-k}{2}>0$, where $k\ge4$ is the size of the class. This sum is a nonnegative integer. Repeating the change whenever a class contains at least four roots therefore produces a reduction in which every class has multiplicity at most three.

At that point there are at least three distinct residue classes, since two classes can contain at most six roots. Choose one representative from each of three distinct classes.

A projective transformation over $\Q$ with matrix entries integral at 11 and determinant a unit at 11 sends three root representatives to $0,1,\infty$. For example, for representatives $a,b,c$, use
\[
 z\longmapsto
 [\det(z,a)\det(b,c):\det(z,c)\det(b,a)].
\]
Its determinant is a product, up to sign, of the pairwise determinants of $a,b,c$. Their reductions represent distinct projective classes and are therefore pairwise nonproportional. Each determinant is nonzero modulo 11, so the reduction of the transformation is invertible.

Reduction of the transformed binary septic over $\F$ therefore gives, up to a nonzero scalar, a product of seven normalized factors. They are $U-rV$ for finite $r$ and $V$ for $\infty$. The roots are $0,1,\infty$ and a nondecreasing list of four further entries in $\{0,\ldots,10,\infty\}$. No root occurs more than three times.

\subsection*{Finite-field check}
The prime $11$ is the smallest prime greater than seven. All $\binom7j$ are units modulo $11$, and the projective line has only twelve residue classes. Invertibility permits reduction of the divided coefficients. Full rank still requires a separate check.

The four extra roots form a multiset drawn from twelve classes, so there are initially $\binom{15}{4}=1{,}365$ choices. For each of $0,1,\infty$, twelve choices put at least three extra copies in that class. Each of the other nine classes rules out the one choice consisting of four extra copies of that class. These exclusions are disjoint, leaving $1{,}365-36-9=1{,}320$ admissible lists.

Encode infinity by 11 and multiply the seven factors, storing the product coefficients $c_j$ in increasing powers of $V$. For division by $\binom7j$, the inverses modulo 11 are \[(1,8,10,6,6,10,8,1).\] For each admissible list, at least one of the five four-row minors of $(c_{r+j}/\binom7{r+j})$ is nonzero. The following Python code specifies the complete check.

\par\medskip
\noindent\begin{minipage}{\linewidth}
\small
\begin{verbatim}
from collections import Counter
from itertools import combinations, permutations
from itertools import combinations_with_replacement
from math import prod

perms = [(s, (-1)**sum(s[i] > s[j] for i, j in combinations(range(4), 2)))
         for s in permutations(range(4))]
checked = 0
for extra in combinations_with_replacement(range(12), 4):
    roots = (0, 1, 11) + extra
    if max(Counter(roots).values()) > 3:
        continue
    c = [1]
    for r in roots:
        if r == 11:
            c = [0] + c
        else:
            c = [(a - r*b) % 11 for a, b in zip(c + [0], [0] + c)]
    h = [a*b % 11 for a, b in zip(c, (1, 8, 10, 6, 6, 10, 8, 1))]
    def det(rows):
        return sum(sign*prod(h[rows[i] + s[i]] for i in range(4))
                   for s, sign in perms) % 11
    assert any(det(rows) for rows in combinations(range(5), 4))
    checked += 1
assert checked == 1320
\end{verbatim}
\end{minipage}
\par\medskip

The computation proves rank four after reduction modulo $11$. The chosen representatives and the inverse binomial coefficients are integral at $11$, so a minor with nonzero reduction already has a nonzero rational value. Rank invariance under the projective changes then gives rank four for $G$, proving Lemma~\ref{lem:rank}. The corresponding Lean checks are listed in Section~\ref{sec:sharpness}.

\section*{AI assistance and author responsibility}
The author used ChatGPT (OpenAI) to explore proof strategies, develop mathematical arguments, write Lean scripts, and draft and revise the manuscript. Claude (Anthropic) assisted with critical review of drafts and verification materials. The Lean kernel checked the formal results listed in Section~\ref{sec:sharpness}. The author is responsible for the final content.

\end{document}